\documentclass[12pt,a4paper]{article}%
\usepackage[utf8]{inputenc}
\usepackage{hyperref}
\usepackage{amsmath}
\usepackage{amsfonts}
\usepackage{amssymb}
\usepackage{xcolor}
\usepackage{graphicx}%
\providecommand{\U}[1]{\protect\rule{.1in}{.1in}}
\newtheorem{theorem}{Theorem}

\newtheorem{conjecture}[theorem]{Conjecture}
\newtheorem{corollary}[theorem]{Corollary}

\newtheorem{lemma}[theorem]{Lemma}

\newtheorem{proposition}[theorem]{Proposition}

\newenvironment{proof}[1][Proof]{\noindent\textbf{#1.} }{\ \hfill \rule{0.5em}{0.5em}\bigskip}
\graphicspath{{Slike/}}

\begin{document}

\title{Eight-cycles in folded cubes and double generalized Petersen graphs}
\author{Martin Knor$^{1}$, Riste \v{S}krekovski$^{2,3}$\\[0.3cm]
{\small $^{1}$ \textit{Slovak University of Technology in Bratislava, Faculty of
Civil Engineering,}}\\
{\small \textit{Department of Mathematics, Bratislava, Slovakia}}\\[0.1cm]
{\small $^{2}$ \textit{University of Ljubljana, Faculty of Mathematics and
Physics, Ljubljana, Slovenia}}\\[0.1cm]
{\small $^{3}$ \textit{University of Novo Mesto, Faculty of Information
Studies, Novo Mesto, Slovenia}}}
\date{}
\maketitle

\begin{abstract}
For integers $\ell,\lambda,m$, a graph is $[\ell,\lambda,m]$\emph{-cycle regular} if every path on $\ell+1$ vertices belongs to exactly $\lambda$ cycles of length $m$.
Klobas and Krnc [Discrete Appl.\ Math.\ \textbf{364} (2025) 74--98] conjectured that for $n\geq9$ every edge of the folded cube $FQ_{n}$ belongs to $27n^{3}-160n^{2}+291n-158$ cycles of length $8$.
We prove this conjecture by lifting $FQ_n$ to the hypercube $Q_{n}$.
The same lifting argument applies to every even $m\geq4$, when $n>m$ or $n$ is odd and $n>m/2$.
For fixed $m$ the count is a polynomial in $n$ whose leading coefficient counts connected chord diagrams.
Further, we give a linear-time recognition algorithm for folded cubes.
Finally, using a result on $8$-cycles we characterize isomorphisms of double generalized Petersen graphs $DP(n,k)$.
For odd $n$ the graphs $DP(n,k)$, where $1\leq k<n/2$, are pairwise non-isomorphic.
For even $n$ it holds that $DP(n,k)\cong DP(n,l)$ if and only if $l\equiv\pm k$ or $kl\equiv\pm 1$ modulo $n/2$.
\end{abstract}

\textit{Keywords:} cycle regular graph; folded cube; hypercube; double
generalized Petersen graph; graph isomorphism; recognition algorithm.

\textit{AMS Subject Classification numbers:} 05C38, 05C60, 05C85

\section{Introduction}

Mollard \cite{Mollard} introduced the notion of cycle regularity.
For integers $\ell,\lambda,m$ a simple graph $G$ is $[\ell,\lambda,m]$\emph{-cycle
regular} if every path on $\ell+1$ vertices of $G$ belongs to exactly $\lambda$ different cycles of length $m$.
Mollard described two families of $[3,1,6]$-cycle regular graphs and showed that maximum $[3,1,6]$-cycle regular graphs are related to hypercubes.
Fouquet and Hahn \cite{FouquetHahn} studied the symmetry of cycle regular graphs. 
Krnc and Wilson \cite{KrncWilson} described all $[1,\lambda,8]$-cycle regular generalized Petersen graphs and used the number of $8$-cycles through an edge to recognize generalized Petersen graphs in linear time.
Klobas and Krnc \cite{KlobasKrnc} extended this approach to three highly symmetric families, namely to $I$-graphs, double generalized Petersen graphs and folded cubes, but for folded cubes their algorithm is not linear.

The $n$-dimensional \emph{folded cube} $FQ_{n}$ is obtained from the hypercube $Q_{n}$ by identifying antipodal vertices, or equivalently from $Q_{n-1}$ by joining every vertex to its antipodal vertex.
(For $n\le 2$ one has to discarded loops and parallel edges.)
Folded cubes were studied by Brouwer \cite{Brouwer1983} and later by El-Amawy and Latifi \cite{LatifiElAmawy} as interconnection networks.
Xu and Ma \cite{XuMa} studied their cycles, and Mirafzal \cite{Mirafzal} determined their automorphism groups for dimensions above the small exceptions.
Klobas and Krnc \cite{KlobasKrnc} determined the values $\lambda$ for which $FQ_{n}$ is $[1,\lambda,4]$-, $[1,\lambda,6]$- and $[2,\lambda,6]$-cycle regular.
For $8$-cycles they computed the value of $\lambda$ for $n\leq14$ and posed the following conjecture.

\begin{conjecture}
[Conjecture 8 in \cite{KlobasKrnc}]\label{Con_KK}
For $n\geq9$, the folded cube $FQ_{n}$ is $[1,27n^{3}-160n^{2}+291n-158,8]$-cycle regular.
\end{conjecture}

The \emph{double generalized Petersen graph} $DP(n,k)$, introduced by Zhou and Feng \cite{ZhouFeng}, is defined for $n\geq3$ and $1\leq k<n/2$ on the vertex set $\{u_{i},w_{i},x_{i},y_{i}:i\in\mathbb{Z}_{n}\}$ with the \emph{outer edges} $u_{i}u_{i+1}$ and $x_{i}x_{i+1}$, the \emph{inner edges} $w_{i}y_{i+k}$ and $y_{i}w_{i+k}$, and the \emph{spokes} $u_{i}w_{i}$ and $x_{i}y_{i}$.
Kutnar and Petecki \cite{KutnarPetecki} described their automorphisms and several structural properties. Qin, Xia and Zhou \cite[Lemma 3.4]{QinXiaZhou} determined when $DP(n,k)$ is isomorphic to a generalized Petersen graph.
For odd $n$ and $\gcd(n,k)=1$, the graph $DP(n,k)$ is isomorphic to the generalized Petersen graph $G(2n,s)$ with $s$ even and $ks\equiv\pm1$ modulo $n$, so in this case the parameters are distinguished by the result of Steimle and Staton \cite{SteimleStaton}.
The vertex-transitive members were characterized by Zhou and Feng \cite{ZhouFeng2014} (see also \cite[Theorem 6]{ConderEstelyiPisanski}).
For even $n$, Conder, Est\'{e}lyi and Pisanski \cite[Proposition 4]{ConderEstelyiPisanski} and Klobas and Krnc \cite[Theorem 3]{KlobasKrnc} gave the isomorphism $DP(n,k)\cong DP(n,n/2-k)$.
The same shift appears in the proof of Zhou and Feng \cite[Lemma 4]{ZhouFeng} for $n=2p$, where $p\equiv1$ modulo $4$ is prime and $k^{2}\equiv-1$ modulo $p$.
Klobas and Krnc noted (\cite{KlobasKrnc}) that in general the characterization of isomorphisms among double generalized Petersen graphs is an open problem.

Finally, in \cite{KlobasKrnc} Klobas and Krnc recognized folded cubes in $O(\left\vert E\right\vert \log\left\vert V\right\vert )$ time and asked whether this can be done in linear time.

In this paper we address the three above mentioned problems from \cite{KlobasKrnc}.
We prove Conjecture \ref{Con_KK} by lifting cycles to $Q_{n}$ and counting them according to the number of directions they use.
This gives the factorization $(n-1)(n-2)(27n-79)$ of the conjectured polynomial. 
We show that for every fixed even $m$, the number of $m$-cycles through an edge of $FQ_{n}$ is, for sufficiently large $n$, a polynomial in $n$ whose leading coefficient is the number of connected chord diagrams with $m/2$ chords.
We also recognize folded cubes in linear time by a breadth-first labeling, which returns an explicit isomorphism.

In double generalized Petersen graphs the numbers of $8$-cycles through outer edges, spokes and inner edges distinguish the spokes, up to two exceptional isomorphism classes.
Analysing how an isomorphism permutes the outer and the inner cycles then gives the criterion of Theorem~{\ref{Tm_DP}} stated below.
For odd $n$ the graphs $DP(n,k)$ are pairwise non-isomorphic, and for $n=2m$ we have $DP(n,k)\cong DP(n,l)$ if and only if $l\equiv\pm k$ or $kl\equiv\pm 1\pmod{m}$.
This has the same form as the criterion of Steimle and Staton \cite{SteimleStaton} for the generalized Petersen graphs $G(m,k)$ and $G(m,l)$.

\section{Cycles in folded cubes}

\begin{figure}[ht]
\begin{center}
\includegraphics[scale=0.9]{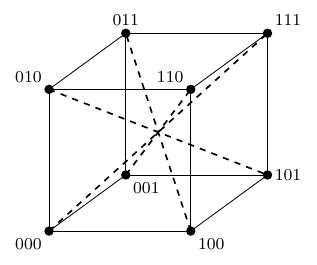}
\end{center}
\caption{The folded cube $FQ_{4}$, drawn as the cube $Q_{3}$ with vertices in $\mathbb{Z}_{2}^{3}$.
The solid edges correspond to the directions $e_{1},e_{2},e_{3}$, and the dashed edges join antipodal vertices, i.e., they correspond to the direction $e_{4}=e_{1}+e_{2}+e_{3}$.
The graph is isomorphic to $K_{4,4}$ and illustrates an exceptional case $n=4$ in the count of $8$-cycles.}%
\label{Fig01}
\end{figure}

Let $\mathbf{1}=(1,\ldots,1)\in\mathbb{Z}_{2}^{n}$ and let $e_{1},\ldots,e_{n}$ be the standard basis of $\mathbb{Z}_{2}^{n}$.
The hypercube $Q_{n}$ is the Cayley graph of $\mathbb{Z}_{2}^{n}$ with respect to $\{e_{1},\ldots,e_{n}\}$, and the folded cube $FQ_{n}$ is the Cayley graph of the
quotient group $\Gamma_{n}=\mathbb{Z}_{2}^{n}/\langle\mathbf{1}\rangle$ with
respect to the images of $e_{1},\ldots,e_{n}$.
Notice that choosing the representative with last coordinate $0$ identifies $\Gamma_{n}$ with $\mathbb{Z}_{2}^{n-1}$.
The images of $e_{1},\ldots,e_{n-1}$ give the hypercube edges, and the image of $e_{n}$ equals $e_{1}+\cdots+e_{n-1}$, i.e.\ it gives the diagonal edges of $Q_{n-1}$, see \cite{KlobasKrnc}.
We take $FQ_{1}=K_{1}$ and $FQ_{2}=K_{2}$.
The map $\pi:Q_{n}\rightarrow FQ_{n}$ defined by $\pi(x)=x+\langle\mathbf{1}\rangle$ is a $2$-fold covering projection for $n\geq3$.
For illustration, the folded cube $FQ_{4}$ is shown in Figure \ref{Fig01}.

A walk of length $t$ in $Q_{n}$ or in $FQ_{n}$ ($n\geq3$) is determined by its initial vertex and by its \emph{word} $w_{1}w_{2}\cdots w_{t}$, where $w_{i}\in\{1,\ldots,n\}$ is the \emph{direction} of the $i$-th edge.
Notice that a walk is closed in $Q_{n}$ if and only if every direction appears in its word an even number of times.
Consequently, a walk in $FQ_{n}$ is closed if and only if either all directions appear an even number of times, or all directions appear an odd number of times (see also Remark 12 in \cite{KlobasKrnc}).
In the latter case no direction can appear $0$ number of times.
For a graph $G$, a path $P$ of $G$ and an integer $m$ we denote by $c_{m}(G,P)$ the
number of cycles of length $m$ in $G$ which contain $P$.
Thus $G$ is $[\ell,\lambda,m]$-cycle regular if and only if $c_{m}(G,P)=\lambda$ for every path $P$ on $\ell+1$ vertices.

\subsection{Lifting lemma}

\begin{lemma}
\label{Lemma_lift}
Let $m\geq3$ and $n\geq3$ be integers such that $n>m/2$, and either $n>m$ or $n\not \equiv m$ modulo $2$.
Let $P$ be a path in $FQ_{n}$ with at least one and at most $m-1$ edges, and let $\tilde{P}$ be a lift of $P$ in $Q_{n}$.
Then $\tilde{P}$ is a path and
$$
c_{m}(FQ_{n},P)=c_{m}(Q_{n},\tilde{P}).
$$
\end{lemma}

\begin{proof}
A walk has a unique lift once its initial vertex is fixed.
So reading the word of $P$ we get that $\tilde{P}$ is a path.

Now let $W$ be a closed walk of length $m$ in $FQ_{n}$ with a lift $\tilde{W}$.
The sum of directions of $W$ is either $0$ or $\mathbf{1}$.
The latter would require all $n$ directions to occur an odd number of times, giving $n\leq m$ and $m\equiv n$ modulo $2$, contrary to the assumptions.
Thus $\tilde{W}$ is closed.

Any two vertices of $\tilde{W}$ are joined along its shorter segment by at most $m/2<n$ edges, so they cannot be antipodal.
Hence, two positions of $W$ carry the same vertex exactly when the corresponding positions of $\tilde{W}$ do.
So $W$ is a cycle if and only if $\tilde{W}$ is a cycle.

Now fix an orientation of $P$ and the corresponding orientation of
$\tilde{P}$. Traversing cycles first along these paths makes lifting
and projection inverse operations, giving the required bijection.
\end{proof}

For $n\ge 3$, both $Q_{n}$ and $FQ_{n}$ are 2-arc transitive.
I.e., their groups1 of automorphisms act transitively of directed paths of length $2$.
So fix an oriented edge $uv$.
Each cycle through $uv$ has exactly one continuation $uvw$ along the cycle, and the $n-1$ choices of $w$ give the same number of cycles.
Hence both graphs are $[1,\lambda,m]$- and $[2,\lambda^{\prime},m]$-cycle regular for every $m$, where $\lambda^{\prime}=\lambda/(n-1)$.
So Lemma~{\ref{Lemma_lift}} yields the following.

\begin{corollary}
\label{Cor_transfer}
Let $m\geq 3$, $n\geq3$ and $\ell\in\{1,2\}$ be such that $n>m/2$, and either $n>m$ or $n\not \equiv m$ modulo $2$.
If $Q_{n}$ is $[\ell,\lambda,m]$-cycle regular, then $FQ_{n}$ is $[\ell,\lambda,m]$-cycle regular.
\end{corollary}

For $m=4$ the conditions of Corollary \ref{Cor_transfer} hold precisely for $n=3$ and $n\geq5$, for $m=6$ precisely for $n=5$ and $n\geq7$, and for $m=8$ precisely for $n\in\{5,7\}$ and $n\geq9$.
These are exactly the generic cases in Theorems 5, 6 and 7 of \cite{KlobasKrnc} and in the computational evidence for Conjecture \ref{Con_KK}.

\subsection{Counting cycles in hypercubes}

For $j\geq2$, let $a_{j}(m)$ denote the number of $m$-cycles of $Q_{j}$ which contain a fixed edge and use all $j$ directions.
By symmetry, this number is independent of the choice of edge.

\begin{lemma}
\label{Lemma_subcubes}
Let $m\geq4$ be even and $n\geq 2$.
Then every edge of $Q_{n}$ lies in
$$
\sum_{j=2}^{m/2}\binom{n-1}{j-1}a_{j}(m)
$$
cycles of length $m$, where a binomial coefficient is zero if its lower index exceeds its upper index.
\end{lemma}

\begin{proof}
Let $C$ be an $m$-cycle of $Q_{n}$ through a fixed edge $e$ of direction $1$, and let $D$ be the set of directions used by $C$.
Every direction in $D$ appears at least twice, so $2\leq\left\vert D\right\vert \leq m/2$.
For each of the $\binom{n-1}{j-1}$ sets $D$ of size $j$ containing $1$, there is a unique subcube through $e$ spanned by $D$.
And this subcube contains exactly $a_{j}(m)$ cycles through $e$ using all directions in $D$.
\end{proof}

Notice that $a_{m/2}(m)>0$.
The word obtained by writing $1,2,\ldots,m/2$ twice defines an $m$-cycle of $Q_{m/2}$, since the shorter of any two complementary nonempty segments has distinct directions and therefore nonzero sum.

\begin{lemma}
\label{Lemma_constants}
It holds that $a_{2}(8)=0$, $a_{3}(8)=4$ and $a_{4}(8)=162$.
\end{lemma}

\begin{proof}
Since $Q_{2}$ has only four vertices, it has no $8$-cycles.
Every $8$-cycle of $Q_{3}$ is a Hamiltonian cycle, and every Hamiltonian cycle is obtained grom $Q_3$ by removing a perfect matching.
So choose an arbitrary edge of $Q_n$.
It is easy to see that this edge can be completed to a perfect matching leaving a Hamiltonian cycle in exactly two ways.
(Visualize $Q_{3}$ as $K_{4,4}$ without $1$-factor.)
So $Q_3$ has $3\cdot 2=6$ Hamiltonian cycles.
Each contains $8$ of the $12$ edges (and uses all three directions), hence $a_{3}(8)=6\cdot8/12=4$.

Let us now consider $Q_{4}$.
An $8$-cycle of $Q_{4}$ using all four directions uses each of them exactly twice.
Fix an oriented edge $e$ of direction $a$. Reading the word of such a cycle starting with $e$, we obtain a word $w_{1}\cdots w_{8}$ with $w_{1}=a$ in which each of the letters $a,b,c,d$ appears twice.
Such a closed walk is a cycle if and only if no proper cyclic factor of length $2,4$ or $6$ has all letters appearing an even number of times.
Since a factor of length $6$ is complementary to a factor of length $2$, this means precisely that the cyclic word contains no factor $xx$ and no factor $xyxy$.
To enumerate the words in Table~{\ref{Tab_words}}, start with $a$ and append either an already used letter that has occurred only once or the first unused letter in the order $b,c,d$.
Discard prefixes with a forbidden factor and test the factors across the join when the word is complete.
This gives $27$ words.
Since permuting $b,c,d$ each of them gives $3!$ words, we obtain $a_{4}(8)=27\cdot6=162$.
\end{proof}

\begin{table}[ht]
\begin{center}
\begin{tabular}
[c]{lllllll}%
\texttt{abacbdcd} & \texttt{abacdbcd} & \texttt{abacdbdc} &
\texttt{abacdcbd} & \texttt{abcabdcd} & \texttt{abcacdbd} &
\texttt{abcadbcd}\\
\texttt{abcadbdc} & \texttt{abcadcbd} & \texttt{abcadcdb} &
\texttt{abcbadcd} & \texttt{abcbdacd} & \texttt{abcbdadc} &
\texttt{abcbdcad}\\
\texttt{abcdabcd} & \texttt{abcdabdc} & \texttt{abcdacbd} &
\texttt{abcdacdb} & \texttt{abcdadbc} & \texttt{abcdadcb} &
\texttt{abcdbacd}\\
\texttt{abcdbadc} & \texttt{abcdbcad} & \texttt{abcdbdac} &
\texttt{abcdcabd} & \texttt{abcdcadb} & \texttt{abcdcbad} &
\end{tabular}
\end{center}
\caption{The $27$ words of $8$-cycles of $Q_{4}$ which start with 
direction $a$ and use all four directions, up to renaming the directions
$b,c,d$ (in each word the letters $b,c,d$ appear first in this order).}
\label{Tab_words}
\end{table}

\subsection{Proof of Conjecture \ref{Con_KK}}

\begin{theorem}
\label{Tm_main}
For $n\in\{5,7\}$ and for every $n\geq9,$ the folded cube $FQ_{n}$ is
$$
\lbrack1,(n-1)(n-2)(27n-79),8]\text{-cycle regular}%
$$
and $[2,(n-2)(27n-79),8]$-cycle regular.
\end{theorem}

\begin{proof}
By Lemmas~{\ref{Lemma_subcubes}} and~{\ref{Lemma_constants}}, every edge of
$Q_{n}$ lies in
$$
4\binom{n-1}{2}+162\binom{n-1}{3}=(n-1)(n-2)\left(  2+27(n-3)\right)
=(n-1)(n-2)(27n-79)
$$
cycles of length $8$.
Division by $n-1$ gives $(n-2)(27n-79)$ cycles through a two-edge path.
The hypotheses of Corollary \ref{Cor_transfer} with $m=8$ hold in each stated dimension, so both counts are true for $FQ_{n}$.
\end{proof}

We remark that expanding $(n-1)(n-2)(27n-79)$ gives $27n^{3}-160n^{2}+291n-158$, so Conjecture~{\ref{Con_KK}} holds.

Counting edge-cycle incidences, the proof gives $2^{n-4}n(n-1)(n-2)(27n-79)$ cycles of length $8$ in $Q_{n}$, which is the formula recorded by Weisstein in OEIS sequence A364688 \cite{OEIS}.
However, this formula is supported only by computation, and neither a proof nor a reference to one is given.
For $n=4,6,8$ the hypotheses of Lemma \ref{Lemma_lift} fail, and the values of
$\lambda$ computed in \cite{KlobasKrnc} are $36$, $3580$ and $10794$.

More generally, Lemmas~{\ref{Lemma_lift}} and~{\ref{Lemma_subcubes}} imply that for every even $m\geq4$ and every $n$ with $n>m$ or with $n$ odd and $n>m/2$, the folded cube $FQ_{n}$ is $[1,\lambda,m]$-cycle regular with
\begin{equation}
\lambda=\sum_{j=2}^{m/2}\binom{n-1}{j-1}a_{j}(m).
\label{For_cyclePolynomial}%
\end{equation}
The right-hand side is a polynomial in $n$ of degree $m/2-1$ with leading coefficient $a_{m/2}(m)/(m/2-1)!$.
This makes precise the remark from \cite{KlobasKrnc} that $\lambda$ is in $O(n^{m/2-1})$.

\subsection{The leading coefficient and connected chord diagrams}

A \emph{chord diagram} on $2r$ numbered positions is a pairing of $1,\ldots,2r$ in cyclic order.
In its \emph{intersection graph}, two chords are adjacent if their endpoints alternate.
A chord diagram is \emph{connected} if its intersection graph is connected, and we denote by $\kappa_{r}$ the number of connected chord diagrams on $2r$ positions.

\begin{proposition}
\label{Prop_chords}
For every integer $r\geq2,$
$$
a_{r}(2r)=(r-1)!\,\kappa_{r}.
$$
In particular, $\kappa_{r}$ is the leading coefficient of (\ref{For_cyclePolynomial}) for $m=2r$.
\end{proposition}

\begin{proof}
In fact, this was already observed in the proof of Lemma~{\ref{Lemma_constants}} for $Q_4$.
Fix an orientation of the given edge.
A cycle counted by $a_{r}(2r)$ has a unique traversal beginning with this oriented edge, and its word uses each direction exactly twice.
Pairing the two occurrences of every direction gives a chord diagram.
The walk is a cycle if and only if no nonempty proper subpath contains all pairs twice.

Thus, the cycle words correspond exactly to connected chord diagrams with their chords labeled by directions.
The chord containing position $1$ has the direction of the fixed edge, and the remaining chords can be labeled in $(r-1)!$ ways.
\end{proof}

In \cite{SteinLinked} Stein gives the recurrence
$$
\kappa_{1}=1,\qquad \kappa_{r}=\sum_{j=1}^{r-1}(2j-1)\kappa_{j}\kappa_{r-j}\quad(r\geq2).
$$
The first values for $r\geq2$ are $1,4,27,248,2830$.
Recall that $x!!=x(x-2)(x-4)...$ terminating with $2$ if $x$ is even and by $1$ if it is odd.
By the asymptotic formula of Stein and Everett \cite{SteinEverettLinked},
$$
\kappa_{r}\sim \frac{(2r-1)!!}{e}
\qquad\text{and so}\qquad
a_{r}(2r)\sim \frac{(2r)!}{e\,r\,2^{r}}
\quad\text{as }r\to\infty.
$$

Since $\kappa_{5}=248$ and $\kappa_{6}=2830$, every edge of $Q_n$ lies in $248n^4+O(n^3)$ cycles of length $10$ and in $2830n^5+O(n^4)$ cycles of length $12$.
By (\ref{For_cyclePolynomial}), the same holds for every edge of $FQ_n$ when $n\ge 11$ in the case of $10$-cycles, and when $n\ge 13$ in the case of $12$-cycles.

\section{Linear time recognition of folded cubes}

Now we present a linear time algorithm recognizing folded cubes.
It gives labels to vertices similarly as the algorithm used for the recognition of hypercubes \cite{Bhat, HammackImrichKlavzar}.
The motivation for this approach is that vertices at ``small" distance from a given vertex in $Q_n$ and $FQ_n$ induce isomorphic graphs.
For a graph of order $2^{n-1}$, the algorithm uses labels with $n$ bits and an array of $2^{n}$ entries.
For $x\in\mathbb{Z}_{2}^{n}$ we denote by $\left\vert x\right\vert $ the weight of $x$.
We write $x\vee y$ and $x\wedge y$ for the coordinate-wise disjunction and conjunction, respectively.

\medskip

\noindent\textbf{Algorithm R.}
Input is a finite undirected graph $G$ given by adjacency lists.

\begin{itemize}
\item[R1)]
Reject any graph that is not simple or connected.
Reject unless the order is a power of two, and set $n=1+\log_{2}\left\vert V(G)\right\vert$.
For $n\leq5$, decide whether $G\cong FQ_{n}$ by extending partial bijections that preserve adjacency and nonadjacency.
On acceptance return the resulting isomorphism, and stop in either case.
For $n\geq6$, proceed only if $G$ is $n$-regular.

\item[R2)]
Choose a vertex $r$, compute the distance levels of the breadth-first search from $r$, and reject if some vertex is at distance more than $\left\lfloor n/2\right\rfloor$ from $r$.
Put $L(r)=0$ and assign the labels $e_{1},\ldots,e_{n}$ to the $n$ neighbors of $r$.

\item[R3)]
For $k=2,\ldots,\left\lfloor n/2\right\rfloor $ and every vertex $v$ at distance $k$ from $r$ define $L(v)$ as follows.
If $k<n/2$, let $L(v)$ be the disjunction of the labels of all neighbors of $v$ at distance $k-1$.
If $k=n/2$, choose a neighbor $u_{1}$ of $v$ at distance $k-1$, find a distinct neighbor $u_{2}$ of $v$ at distance $k-1$ with $\left\vert L(u_{1})\vee L(u_{2})\right\vert =k$ (reject if there is none) and let $L(v)=L(u_{1})\vee
L(u_{2})$.

\item[R4)]
For every vertex $v$, let $c(v)\in\mathbb{Z}_{2}^{n-1}$ be the vector obtained from $L(v)$ by complementing it if its last coordinate is $1$, and then by deleting the last coordinate (regardless of its original value).

\item[R5)]
Accept and return $c$ if the vectors $c(v)$ are pairwise distinct and for every edge $uv$ the vector $c(u)+c(v)$ is either a unit vector or the all-ones vector of $\mathbb{Z}_{2}^{n-1}$. In all other cases, reject.
\end{itemize}

\begin{theorem}
\label{Tm_recognition}
Algorithm R decides in $O(1+\left\vert V(G)\right\vert +\left\vert E(G)\right\vert )$ time whether a graph $G$ is isomorphic to a folded cube, and returns an isomorphism on acceptance.
\end{theorem}

\begin{proof}
We prove the theorem through three claims.
Since graphs of order at most $16$ are handled by step R1, in Claims A and B we consider the case $n\geq6$.

\medskip

\noindent\textbf{Claim A.}
\emph{If R5) accepts $G$, then $c$ is an isomorphism from $G$ to $FQ_{n}$.}

\noindent Recall that we identify the vertex set of $FQ_{n}$ with $\mathbb{Z}_{2}^{n-1}$, two vertices being adjacent if and only if their sum is a unit vector or the all-ones vector.
Since the vectors $c(v)$ are pairwise distinct and $\left\vert V(G)\right\vert =2^{n-1}$, the map $c$ is a bijection, and by R5) it maps edges of $G$ to edges of $FQ_{n}$.
Hence $c$ is an isomorphism.
Notice that this holds regardless of the way the labels $L$ were computed in steps R2) and R3).

\medskip

\noindent\textbf{Claim B.}
\emph{If $G\cong FQ_{n}$ with $n\geq 6$, then Algorithm R accepts $G$.}

\noindent Since $FQ_{n}$ is vertex-transitive and every permutation of the
directions $1,\ldots,n$ induces an automorphism of $FQ_{n}$, we may assume
that $G=FQ_{n}$, $r=\langle\mathbf{1}\rangle$ is the identity of $\Gamma_{n}=\mathbb{Z}_{2}^{n}/\langle\mathbf{1}\rangle$ and the neighbor of $r$ which obtained the label $e_{i}$ in R2) is $e_{i}+\langle\mathbf{1}\rangle$.
The vertex $x+\langle\mathbf{1}\rangle$ is at distance $\min\{\left\vert x\right\vert ,n-\left\vert x\right\vert \}$ from $r$, so every vertex is at distance at most $\left\lfloor n/2\right\rfloor$ from $r$.
We show by induction on $k$ that every vertex $v$ at distance $k$ from $r$ receives a label $L(v)$ with $v=L(v)+\langle\mathbf{1}\rangle$ and $\left\vert L(v)\right\vert =k$.
For $k\leq1$ this holds by R2).

Let $2\leq k<n/2$ and let $v=x+\langle\mathbf{1}\rangle$ with $\left\vert x\right\vert =k$.
The neighbors of $v$ are $x+e_{i}+\langle\mathbf{1}\rangle$, $i\in\{1,\ldots,n\}$, and such a neighbor is at distance $k-1$ from $r$ if and only if $i$ is in the support of $x$ (i.e. if $i$-th coordinate of $x$ is $1$).
By the induction hypothesis their labels are $x+e_{i}$, and the disjunction of these $k\geq2$ labels equals $x$.

Let now $n$ be even and $k=n/2$.
Then $v=x+\langle\mathbf{1}\rangle$ with $\left\vert x\right\vert =\left\vert \bar{x}\right\vert =k$, where $\bar{x}=x+\mathbf{1}$, and all $n$ neighbors of $v$ are at distance $k-1$.
Their labels are $x+e_{i}$ for $i$ in the support of $x$, and $\bar{x}+e_{j}$ for $j$ in the support of $\bar{x}$.
Disjunction of two distinct labels of the first kind (resp. the second kind) equals $x$ (resp. $\bar{x}$), so it has weight $k$.
On the other hand, disjunction of a label of the first kind and a label of the second kind has weight $2(k-1)=n-2>k$, since $n\geq6$.
Therefore $u_{2}$ in R3) exists and $L(v)\in\{x,\bar{x}\}$, as required.

Now $c(v)$ is the representative of $L(v)+\langle\mathbf{1}\rangle$ with
the last coordinate $0$, so $c$ is exactly the identification of
$\Gamma_{n}$ with $\mathbb{Z}_{2}^{n-1},$ and the test R5) succeeds. This
establishes Claim B.

\medskip

\noindent\textbf{Claim C.}
\emph{On a nonempty graph, Algorithm R runs in $O(\left\vert V(G)\right\vert +\left\vert E(G)\right\vert)$ time.}

\noindent The checks in step R1) take $O(|V(G)|+|E(G)|)$ time and isomorphism check for $n\le 5$ takes constant time.
In the next steps, every vertex is processed in time proportional to its degree $n$, so the algorithm works in $O(|E(G)|)$ time here.
In R5) the distinctness of the vectors $c(v)$ is checked with a Boolean array of size $2^{n-1}$, and the test for an edge $uv$ takes constant time, since, viewing $z=c(u)+c(v)$ as an $(n-1)$-bit integer, $z$ is a unit vector if and only if $z\not =0$ and $z\wedge(z-1)=0$, and it is the all-ones vector if and only if $z=2^{n-1}-1$.
\end{proof}

Notice that the simplicity test in R1) cannot be omitted.
For instance, replacing the edges $bc$ and $da$ of a $4$-cycle $abcd$ of $FQ_{n}$ by second copies of $ab$ and $cd$ gives an $n$-regular multigraph which, for suitable choices of $r$, passes the tests R2)--R5).

\section{Isomorphic double generalized Petersen graphs}

In this section we prove the following theorem.

\begin{theorem}
\label{Tm_DP}
Let $n\geq3$ and $1\leq k,l<n/2$. If $n$ is odd, then $DP(n,k)\cong DP(n,l)$ if and only if $k=l$.
If $n=2m$ is even, then $DP(n,k)\cong DP(n,l)$ if and only if
$$
l\equiv\pm k\text{ }(\mathrm{mod}\text{ }m)\quad\text{or}\quad kl\equiv
\pm1\text{ }(\mathrm{mod}\text{ }m).
$$
\end{theorem}

\begin{figure}[ht]
\begin{center}
\includegraphics[scale=0.9]{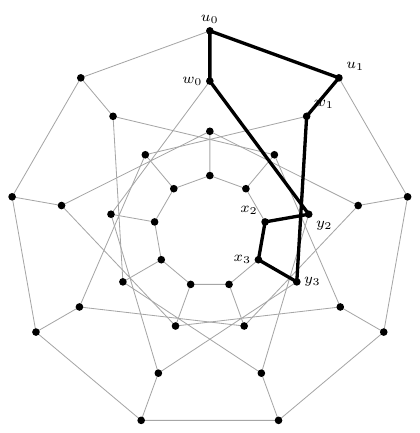}
\end{center}
\caption{The graph $DP(9,2)$.
The outermost and the innermost cycles are the outer cycles $U$ and $X$, and the edges between the two middle layers are the inner edges, which here form one cycle of length $18$.
The bold $8$-cycle $(u_{0},w_{0},y_{2},x_{2},x_{3},y_{3},w_{1},u_{1})$ contains two outer edges, four spokes and two inner edges.}%
\label{Fig02}%
\end{figure}

First we introduce some notation.
In $DP(n,k)$ we denote by $U$ and $X$ the outer cycles $u_{0}u_{1}\cdots u_{n-1}$ and $x_{0}x_{1}\cdots x_{n-1}$, by $J$, $S$ and $I$ the sets of outer edges, spokes and inner edges, respectively, and we let $F=J\cup I$.
Notice that $\left\vert J\right\vert=\left\vert S\right\vert =\left\vert I\right\vert =2n$, $S$ is a perfect matching and $F$ is a $2$-factor of $DP(n,k)$. 
The vertex $w_{i}$ is adjacent to $y_{i+k}$ and $y_{i-k}$, so the inner edges induce canonical double cover of the graph on $\mathbb{Z}_{n}$ with edges $i(i+k)$.
Let $d=\gcd(n,k)$.
The inner edges induce $2d$ cycles of length $n/d$ if $n/d$ is even, and $d$ cycles of length $2n/d$ if $n/d$ is odd.
Every inner cycle alternates between $w$-vertices and $y$-vertices.
The graph $DP(n,k)$ is connected, since every $w$-vertex and every $y$-vertex is joined by a spoke to $U\cup X$.
The rotation $\rho$ given by $z_{i}\mapsto z_{i+1}$ for $z\in\{u,w,x,y\}$ and the involution $\alpha$ which swaps $u_{i}\leftrightarrow x_{i}$ and $w_{i}\leftrightarrow y_{i}$ are automorphisms of $DP(n,k)$, and the group generated by them acts transitively on each of the sets $J$, $S$ and $I$, since $\rho$ rotates each of them and $\alpha$ swaps $u_{i}u_{i+1}\leftrightarrow x_{i}x_{i+1}$, $u_{i}w_{i}\leftrightarrow x_{i}y_{i}$ and $w_{i}y_{i+k}\leftrightarrow y_{i}w_{i+k}$ (see also \cite{KlobasKrnc}).
For an edge $e$ let $\sigma(e)$ be the number of $8$-cycles containing $e$.
Then $\sigma$ is constant on each of $J$, $S$ and $I$, with values denoted by $\sigma_{J},\sigma_{S}$ and $\sigma_{I}$.
The graph $DP(9,2)$ is shown in Figure \ref{Fig02}.

For every $t\in\mathbb{Z}_{n}$ with $2t\not \equiv 0$ modulo $n$ we define $DP(n,t)$ by the same rule.
Since the edge $w_{i}y_{i-t}$ is the edge $y_{j}w_{j+t}$ with $j=i-t$, the graphs $DP(n,t)$ and $DP(n,-t)$ are identical, with the same sets $U,X,J,S$ and $I$. 
Hence $DP(n,t)$ is one of the graphs $DP(n,k)$ with $1\leq k<n/2$.
Finally, the vertices and edges of $DP(n,l)$ are denoted by primes, i.e.\ $u_{i}^{\prime},w_{i}^{\prime},\ldots$ and $J^{\prime},S^{\prime},I^{\prime}$.

\subsection{Isomorphisms}

The following lemma describes isomorphisms which swap outer and inner edges.

\begin{lemma}
\label{Lemma_swap}
Let $n\geq4$ be even and $\gcd(n,k)=1,$ and let $l\in \mathbb{Z}_{n}$ be such that $kl\equiv1$ modulo $n$.
Then there is an isomorphism $\psi:DP(n,k)\rightarrow DP(n,l)$ such that $\psi(S)=S^{\prime}$, $\psi(J)=I^{\prime}$ and $\psi(I)=J^{\prime}$.
\end{lemma}

\begin{proof}
Notice that $k$ and $l$ are odd, since $n$ is even.
Every $i\in \mathbb{Z}_{n}$ can be uniquely written as $i=jk$ with $j=i\cdot l\in\mathbb{Z}_{n}$, and the parity of $j$ is well defined since $n$ is even.
We define
$$
\psi(u_{jk})=\left\{
\begin{array}
[c]{ll}%
w_{j}^{\prime}, & \text{if }j\text{ is even,}\\
y_{j}^{\prime}, & \text{if }j\text{ is odd,}%
\end{array}
\right.  \qquad\psi(w_{jk})=\left\{
\begin{array}
[c]{ll}%
u_{j}^{\prime}, & \text{if }j\text{ is even,}\\
x_{j}^{\prime}, & \text{if }j\text{ is odd,}%
\end{array}
\right.
$$
and
$$
\psi(x_{jk})=\left\{
\begin{array}
[c]{ll}%
y_{j}^{\prime}, & \text{if }j\text{ is even,}\\
w_{j}^{\prime}, & \text{if }j\text{ is odd,}%
\end{array}
\right.  \qquad\psi(y_{jk})=\left\{
\begin{array}
[c]{ll}%
x_{j}^{\prime}, & \text{if }j\text{ is even,}\\
u_{j}^{\prime}, & \text{if }j\text{ is odd.}%
\end{array}
\right.
$$
The map is bijective and takes spokes to spokes.
An inner edge has indices $jk,(j+1)k$ and joins the $w$- and $y$-layers.
The parity change from $j$ to $j+1$ makes its image lie in a single outer layer, with consecutive indices.
An outer edge has indices $jk,(j+l)k$, since $kl\equiv1$ modulo $n$. As $l$ is odd, its image joins the two inner layers with index difference $l$.
Thus $\psi$ maps edges to edges, so it is an isomorphism.
\end{proof}

In \cite[Theorem 3]{KlobasKrnc} we have the following statement.

\begin{lemma}
\label{Lemma_m-k}
Let $n=2m$ and $1\le k<m$.
Then $DP(n,k)\equiv DP(n,m-k)$.
\end{lemma}

Using this lemma we prove one part of Theorem~{\ref{Tm_DP}}.

\begin{lemma}
\label{Lemma_if}
Let $n=2m$ and $1\leq k,l<m$.
If $l\equiv\pm k$ or $kl\equiv \pm1$ modulo $m$, then $DP(n,k)\cong DP(n,l)$.
\end{lemma}

\begin{proof}
The identities $DP(n,t)=DP(n,-t)$ and $DP(n,t)\cong DP(n,m-t)$ identify parameters related by negation or by adding $m$.
Thus $l\equiv\pm k$ modulo $m$ gives $DP(n,k)\cong DP(n,l)$ for any admissible representatives modulo $n$.

Now let $kl\equiv\pm1$ modulo $m$.
We may take $k$ odd, replacing it by $m-k$ if needed.
If $m$ is even, then $k$ is already odd since $kl\equiv\pm 1\pmod m$ implies $\gcd(m,k)=1$.
If $m$ is odd, the two choices have opposite parity.
Now since $k$ is odd and coprime to $m$, it has an inverse $k^{\ast}$ modulo $n$.
By Lemma \ref{Lemma_swap}, $DP(n,k)\cong DP(n,k^{\ast})$. Reducing the inverse modulo $m$ gives $k^{\ast}\equiv\pm l$ modulo $m$, so the first part applies.
\end{proof}

\subsection{Isomorphisms preserve spokes}

In \cite[Theorem~2]{KlobasKrnc} we have the following statement.

\begin{lemma}
\label{Lemma_DP8reg}
The graph $DP(n,k)$ is never $[1,\lambda,8]$-cycle regular unless it is isomorphic to $DP(5,2)$ or $DP(10,2)$.
\end{lemma}

Combined with \cite[Table~9]{KlobasKrnc}, $DP(n,k)$ is $[1,\lambda,8]$-cycle regular precisely for $(n,k)\in\mathcal{E}=\{(5,2),(10,2),(10,3)\}$.

\begin{lemma}
\label{Lemma_spokes}
Let $n\geq3$ and $1\leq k,l<n/2$, with $(n,k),(n,l)\not \in \mathcal{E}$.
Then every isomorphism $\varphi:DP(n,k)\rightarrow DP(n,l)$ satisfies $\varphi(S)=S^{\prime}$.
\end{lemma}

\begin{proof}
Since $(n,k)\not \in \mathcal{E}$, the values $\sigma_{J},\sigma_{S},\sigma_{I}$ are not all equal.
So one of the sets $T\in\{J,S,I\}$ has a value $\sigma_{T}$ which is distinct from the values of the other two sets.
Then $T$ is precisely the set of edges $e$ with $\sigma(e)=\sigma_{T}$.
Since $\varphi$ preserves $8$-cycles, $\varphi(T)$ is the set of edges $e^{\prime}$ of $DP(n,l)$ with $\sigma^{\prime}(e^{\prime})=\sigma_{T}$.
So $\varphi(T)=T^{\prime}$ for some $T^{\prime}\in\{J^{\prime},S^{\prime},I^{\prime}\}$.

If $T=S$, then $\varphi(T)$ is a perfect matching, while $J^{\prime}$ and $I^{\prime}$ are not, so $\varphi(S)=S^{\prime}$.
If $T\in\{J,I\}$, then $T$ induces a $2$-regular graph on half of the vertices, so $T^{\prime}\in \{J^{\prime},I^{\prime}\}$.
In that case $S$ is precisely the set of edges with exactly one end-vertex in $V(T)$, and similarly $S^{\prime}$ is the set
of edges with exactly one end-vertex in $V(T^{\prime})$.
Since $\varphi (V(T))=V(T^{\prime})$, we conclude that $\varphi(S)=S^{\prime}$.
\end{proof}

\subsection{Proof of Theorem~{\ref{Tm_DP}}}

In \cite[Theorem~3]{KlobasKrnc} we have the following statement.

\begin{lemma}
\label{Lemma_DPspecial}
Let $n$ be even and $1\le k<n/2$.
Then $DP(n,k)$ is isomorphic to $DP(n,n/2-k)$.
\end{lemma}

Moreover, the isomorphism from Lemma~{\ref{Lemma_DPspecial}} maps
$u_{i}\mapsto u_{i}$, $w_{i}\mapsto w_{i}$, $x_{i}\mapsto x_{i+m}$, $y_{i}\mapsto y_{i+m}$.
Now we are ready to prove Theorem~{\ref{Tm_main}}.

\medskip\medskip

\begin{proof}
The ``if" part for even $n$ is Lemma \ref{Lemma_if}.
For the converse, let $\varphi:DP(n,k)\rightarrow DP(n,l)$ be an isomorphism.
If $n\leq4$, then $k=l=1$ and the claim follows.
Since isomorphisms preserve the number of $8$-cycles through an edge, if either $(n,k)$ or $(n,l)$ belongs to $\mathcal{E}$, then both do.
Hence $k=l=2$ for $n=5$, or $k,l\in\{2,3\}$ for $n=10$.
In the latter case the desired congruence holds since $3\equiv-2$ modulo $5$.
In the remaining cases $n\geq5$, and by Lemma \ref{Lemma_spokes} we have $\varphi(S)=S^{\prime}$.
Hence $\varphi(F)=F^{\prime}$ (recall that $F=J\cup I$) and $\varphi$ maps components of $F$ to the components of $F^{\prime}$.

Let $H$ be the graph whose vertices are the components of $F,$ two of them being adjacent if some spoke joins them, and define $H^{\prime}$ similarly.
Notice that every inner cycle contains both $w$-vertices and $y$-vertices, so it is adjacent in $H$ to both $U$ and $X$, while there are no spokes between $U$ and $X$ or between two inner cycles.
Hence $H\cong K_{2,q}$, with $\{U,X\}$ as one part and the $q$ inner cycles as the other.
The isomorphism $\varphi$ induces an isomorphism from $H$ to $H^{\prime}$, so $H^{\prime}\cong K_{2,q}$.
We distinguish two cases.

\medskip

\noindent\textbf{Case 1:}
\emph{The isomorphism $\varphi$ maps the outer cycles to the outer cycles.}
In this case we allow $l$ to be any element of $\mathbb{Z}_{n}$, not just $1\le l<n/2$.
We only avoid $2l\not\equiv0\pmod{n}$.
And we show that $2(k-l)\equiv0$ or $2(k+l)\equiv 0$ modulo $n$.
Composing $\varphi$ with the involution $\alpha$ of $DP(n,l)$ if necessary, we may assume that $\varphi(U)=U^{\prime}$ and $\varphi(X)=X^{\prime}$.
An isomorphism between two cycles of length $n$ is of the form $i\mapsto ai+b$ with $a\in\{1,-1\}$, so there are $a,a^{\prime}\in\{1,-1\}$ and $b,b^{\prime}\in\mathbb{Z}_{n}$ such that $\varphi(u_{i})=u_{ai+b}^{\prime}$ and $\varphi(x_{i})=x_{a^{\prime}i+b^{\prime}}^{\prime}$ for every $i$.
Since spokes are mapped to spokes, also $\varphi(w_{i})=w_{ai+b}^{\prime}$ and $\varphi(y_{i})=y_{a^{\prime}i+b^{\prime}}^{\prime}$.
The vertex $w_{i}$ is adjacent to $y_{i+k}$ and $y_{i-k}$, and $w_{j}^{\prime}$ is adjacent to $y_{j+l}^{\prime}$ and $y_{j-l}^{\prime}$, so $ai+b\pm l=a'(i\pm k)+b'$.
For $\delta=b^{\prime}-b$ we obtain
$$
(a^{\prime}-a)i\pm a^{\prime}k+\delta\in\{l,-l\}\quad\text{for every }%
i\in\mathbb{Z}_{n}.
$$
If $a^{\prime}=-a$, then for either fixed sign the left-hand side takes $n$ (if $n$ is odd) or $n/2$ (if $n$ is even) distinct values.
Since $n\ge 5$, the left-hand side has at least $3$ distinct values, a contradiction.
Hence $a^{\prime}=a$, and there are $\varepsilon_{1},\varepsilon_{2}\in\{1,-1\}$ with $a^{\prime}k+\delta\equiv \varepsilon_{1}l$ and $-a^{\prime}k+\delta\equiv\varepsilon_{2}l$ modulo $n$.
If $\varepsilon_{1}=\varepsilon_{2}$, subtracting gives $2k\equiv 0\pmod n$ (recall that $a^{\prime}\in\{1,-1\}$), which is not possible since $1\leq k<n/2$.
Thus $\varepsilon_{2}=-\varepsilon_{1}$.
Now
subtracting gives $2(a^{\prime}k-\varepsilon_{1}l)\equiv 0\pmod n$.
For odd $n$ we obtain $l\equiv\pm k$ modulo $n$, which gives $l=k$ for the original parameters in the range $1\leq k,l<n/2$.
For $n=2m$ we obtain $l\equiv\pm k$ modulo $m$.

\medskip

\noindent\textbf{Case 2:}
\emph{The image of at least one outer cycle under $\varphi$ is an inner cycle.}
Since $\varphi$ induces an isomorphism $K_{2,q}\rightarrow K_{2,q}$, this is possible only if $q=2$, in which case $\varphi$ maps $\{U,X\}$ onto the two inner cycles of $DP(n,l)$, and the two inner cycles of $DP(n,k)$ onto $\{U^{\prime},X^{\prime}\}$.
Hence both $DP(n,k)$ and $DP(n,l)$ have precisely two inner cycles, both of length $n$.
By the description of inner cycles this implies that $n=2m$ is even and either $\gcd(n,k)=1$, or $\gcd(n,k)=2$ and $m$ is odd, and similarly for $l$.

Assume first that $\gcd(n,k)=2$ and $m$ is odd.
Then $k$ is even and $\gcd(m,k)=1$, so $m-k$ is odd and coprime to $m$, i.e.\ $\gcd(n,m-k)=1$.
The isomorphism $DP(n,k)\rightarrow DP(n,m-k)$ from Lemma~{\ref{Lemma_DPspecial}} maps spokes to spokes and the outer cycles to the outer cycles.
Denote this isomorphism by $\Pi_{k}$.
Then $\Pi_{k}^{-1}\circ\varphi:DP(n,m-k)\rightarrow DP(n,l)$ again maps spokes to spokes and the outer cycles onto the inner cycles, so it is again an isomorphism as in Case~2, but now $\gcd(n,m-k)=1$.
Similarly, if $\gcd(n,l)=2$, we replace $\varphi$ by $\varphi\circ\Pi_{l}$.
Since $m-k\equiv-k$ modulo $m$, these replacements do not change the condition we want to prove.
Hence we may assume that $\gcd(n,k)=\gcd(n,l)=1$.

Let $l^{\ast}\in\mathbb{Z}_{n}$ be the inverse of $l$ modulo $n$.
By Lemma~{\ref{Lemma_swap}} there is an isomorphism $\psi:DP(n,l)\rightarrow DP(n,l^{\ast})$ which preserves spokes and swaps outer and inner edges.
Then $\varphi\circ\psi:DP(n,k)\rightarrow DP(n,l^{\ast})$ preserves spokes and maps $\{U,X\}$ to the outer cycles of $DP(n,l^{\ast})=DP(n,-l^{\ast})$, so by Case~1 we obtain $l^{\ast}\equiv\pm k$ modulo $m$.
Multiplying by $l$ we get $kl\equiv\pm 1\pmod m$.
\end{proof}

\medskip

\bigskip\noindent\textbf{Acknowledgments.}~~M.~Knor acknowledges partial
support by Slovak research grants APVV-23-0076, APVV-22-0005,
VEGA 1/0069/23 and VEGA 1/0011/25. R.~\v{S}krekovski acknowledges partial
support by the Slovenian Research and Innovation Agency program P1-0383.

\medskip

{\noindent\textbf{AI declaration.}~~}Results in this manuscript were obtained
with the help of Claude (Anthropic).
The arguments have been reworked and carefully verified by the authors, who take full responsibility for the content of the manuscript.

\end{document}